\documentclass[11pt, reqno]{amsart}
\usepackage[T1]{fontenc}
\usepackage{amsfonts}
\usepackage{amsmath}
\usepackage{amsthm}
\usepackage{amssymb}
\usepackage[textwidth=16cm, textheight=21cm, hmarginratio=1:1, vmarginratio=1:1]{geometry}
\usepackage{graphicx}
\usepackage{xcolor}
\usepackage{mathtools}
\usepackage[colorlinks=true, linkcolor=blue]{hyperref}
\usepackage{cleveref}
\usepackage[english]{babel}
\usepackage{lineno}
\usepackage{float}
\usepackage{rustic}

\newtheorem{theorem}{Theorem}[section]

\newtheorem{lemma}[theorem]{Lemma}
\newtheorem{conjecture}[theorem]{Conjecture}

\usepackage{tikz}
\usetikzlibrary{positioning}
\usetikzlibrary{decorations,arrows}
\usetikzlibrary{decorations.markings}
\numberwithin{equation}{section}

\emergencystretch=\maxdimen
\title[Strong edge coloring of bipartite graphs]{Strong edge coloring of bipartite graphs with restricted Ore-degree}
\author[Eshal Adnan]{Eshal Adnan}
\address[]{Augustana College, Rock Island, IL 61201, USA}
\email{eshaladnan26@augustana.edu}

\author[Runze Wang]{Runze Wang$^\ast$}
\address[]{Department of Mathematics and Computer Science, Augustana College, Rock Island, IL 61201, USA}
\email{runze.w@hotmail.com}
\thanks{$^\ast$Corresponding author}
\date{}

\begin{document}
\sloppy

\begin{abstract}
In a strong edge coloring, any two edges that are incident or joined by a third edge receive distinct colors. The Ore-degree of a graph is the maximum sum of the degrees of the endpoints of an edge. We conjecture that every bipartite graph of Ore-degree $\theta$ admits a strong edge coloring with at most $\lfloor\frac{\theta^2}{4}\rfloor$ colors. We prove the conjecture fractionally and asymptotically; the asymptotic bound has an error term $O(\theta^{7/4}\sqrt{\log\theta})$. We adapt the column method of Luo, Yu, and Zhou by using the degrees of individual neighbors to bound the number of colors needed in each column. We also prove the conjecture for all $S_{1,1,3}$-free bipartite graphs and show that the bound is sharp.
\end{abstract}

\maketitle

\section{Introduction}

All graphs in this paper are finite and simple. For a vertex $v$ of a graph $G$, let $N_G(v)$ denote its neighborhood and let $d_G(v)=|N_G(v)|$ denote its degree. We omit the subscript when the graph is clear from context. Let $\Delta(G)$ (or simply $\Delta$) denote the maximum degree of $G$.

Two distinct edges in $G$ \emph{conflict} if they are incident or if they are not incident but are joined by a third edge. In a \emph{strong edge coloring} of $G$, two edges get distinct colors if they conflict. Equivalently, in a strong edge coloring, each color class is an induced matching. The \emph{strong chromatic index} of $G$, denoted by $\chi'_s(G)$, is the least number of colors in a strong edge coloring of $G$.

Each edge in $G$ conflicts with at most $2(\Delta-1)+2(\Delta-1)^2$ other edges, so a greedy coloring gives $\chi'_s(G)\le 2\Delta^2-2\Delta+1$. Erd\H{o}s and Ne\v{s}et\v{r}il~\cite{EN} conjectured that the strong chromatic index is at most $\frac{5\Delta^2}{4}$ if $\Delta$ is even and at most $\frac{5\Delta^2-2\Delta+1}{4}$ if $\Delta$ is odd. The conjectured bounds are sharp because they can be attained by balanced blow-ups of a cycle of length $5$.

This conjecture is trivial for $\Delta\le 2$ and was proven for $\Delta=3$ independently by Andersen~\cite{Andersen} and by Hor\'ak, He, and Trotter~\cite{HHT}. For bounds when $4\le\Delta\le 6$, see \cite{HSY,WangSix,Zang}.

For sufficiently large $\Delta$, Molloy and Reed~\cite{MR} proved that $\chi'_s(G)\le 1.998\Delta^2$, making the first improvement on the greedy bound. Bruhn and Joos~\cite{BJ} improved the bound to $1.93\Delta^2$. Further improvements include $1.835\Delta^2$~\cite{BPP} and $1.772\Delta^2$~\cite{HDK}. Using local flag algebras, Davey et al.~\cite{DHDKV} obtained $1.73\Delta^2$, and Wang~\cite{WangFlag} improved it to $1.6388\Delta^2$. Wang~\cite{WangStars} subsequently used ordered random star forests to obtain $1.3332\Delta^2$.

For bipartite graphs, Faudree, Schelp, Gy\'arf\'as, and Tuza~\cite{FSGT} conjectured that $\chi'_s(G)\le\Delta(G)^2$. Brualdi and Quinn Massey~\cite{BQM} conjectured the stronger bound $\chi'_s(G)\le pq$, where $p$ and $q$ are the maximum degrees in the two parts. This conjecture has been proven for $\min\{p,q\}\le 3$~\cite{HYZ,Nakprasit}.

A \emph{fractional strong edge coloring} assigns a nonnegative weight to each induced matching so that the weights of the matchings containing any given edge sum to at least $1$. The~\emph{fractional strong chromatic index} $\chi'_{s,f}(G)$ is the minimum total weight of a fractional strong edge coloring of $G$. Luo, Yu, and Zhou~\cite{LYZ} proved that $\chi'_{s,f}(G)\le pq$ for every bipartite graph and that $\chi'_s(G)\le(1+o(1))pq$ as $\max\{p,q\}\to\infty$.

For a graph $G$, the \emph{Ore-degree} of $G$ is defined by
\begin{align*}
   \theta(G)=\max_{uv\in E(G)}\bigl(d_G(u)+d_G(v)\bigr).
\end{align*}

Chen, Huang, Yu, and Zhou~\cite{CHYZ} proposed an Ore-degree analogue of the Erd\H{o}s-Ne\v{s}et\v{r}il Conjecture, stating that $\chi'_s(G)\le\frac{5}{16}\theta^2+O(\theta)$ for graphs of Ore-degree $\theta$. For sufficiently large $\theta$, Wang~\cite{WangStars} proved an upper bound of $0.33332\theta^2$. For bounds at small Ore-degree, see \cite{CCZZ,CHYZ,HKX}. For results on claw-free, planar, and sparse graphs of bounded Ore-degree, see \cite{LL,NY,WangSeven,WangSparse}.

Faudree, Schelp, Gy\'arf\'as, and Tuza~\cite{FSGT} asked whether six colors suffice for bipartite graphs of maximum degree $3$ and Ore-degree at most $5$. Wu and Lin~\cite{WL} proved the bound of $6$ for all bipartite graphs of Ore-degree at most $5$. Nakprasit and Nakprasit~\cite{NN} proved the bound of $9$ for bipartite graphs of Ore-degree at most $6$.

We conjecture that among bipartite graphs of a given Ore-degree, the largest strong chromatic index is attained by a complete bipartite graph whose part sizes differ by at most $1$.

\begin{conjecture}\label{conj:ore}
Every bipartite graph $G$ satisfies
\begin{align*}
   \chi'_s(G)\le\left\lfloor\frac{\theta(G)^2}{4}\right\rfloor.
\end{align*}
\end{conjecture}

Conjecture~\ref{conj:ore} is easy to verify for $\theta(G)\le 4$; see Lemma~\ref{lem:small-ore}. The cases $\theta(G)=5$ and $\theta(G)=6$ follow from the bounds of $6$ and $9$ proven by Wu and Lin~\cite{WL} and Nakprasit and Nakprasit~\cite{NN}, respectively.

Since $\theta(G)\le 2\Delta(G)$, Conjecture~\ref{conj:ore} implies the conjecture of Faudree, Schelp, Gy\'arf\'as, and Tuza that $\chi'_s(G)\le \Delta(G)^2$ for every bipartite graph $G$. The conjectured Ore-degree bound $\lfloor\frac{\theta(G)^2}{4}\rfloor$ is incomparable with the bound $pq$ conjectured by Brualdi and Quinn Massey, where $p$ and $q$ are the maximum degrees in the two parts of $G$. For example, let $G$ be obtained by joining a leaf of one copy of $K_{1,r}$ to a leaf of another copy of $K_{1,r}$, where $r\ge 3$. The centers lie in opposite parts, so $pq=r^2$, whereas $\theta(G)=r+2$ and $\lfloor\frac{\theta(G)^2}{4}\rfloor<r^2$. In contrast, for $K_{1,4}$ we have $pq=4$ and $\lfloor\frac{\theta(K_{1,4})^2}{4}\rfloor=6$.

To see that the bound in Conjecture~\ref{conj:ore} is sharp, let $\theta\ge 2$ be an integer, let $a=\lfloor\frac{\theta}{2}\rfloor$, and let $b=\lceil\frac{\theta}{2}\rceil$. The complete bipartite graph $K_{a,b}$ has Ore-degree $\theta$, and any two of its edges conflict. Thus
\begin{align}
   \chi'_s(K_{a,b})=\chi'_{s,f}(K_{a,b})
   =ab=\left\lfloor\frac{\theta^2}{4}\right\rfloor.
   \label{eq:sharp}
\end{align}

For a bipartite graph $G$ with parts $A$ and $B$, let
\begin{align*}
   W_A(G)=\max_{x\in A}\sum_{b\in N(x)} d(b)\ \text{and}\ W_B(G)=\max_{y\in B}\sum_{a\in N(y)} d(a).
\end{align*}
In this paper, we first prove the following theorem, bounding the fractional strong chromatic index by $W_A(G)$ and the strong chromatic index by $W_A(G)$ plus an error term.

\begin{theorem}\label{thm:general}
Let $G$ be a bipartite graph with parts $A$ and $B$, and let $\theta=\theta(G)$. Then the fractional strong chromatic index satisfies
\begin{align*}
   \chi'_{s,f}(G)\le W_A(G)\le\left\lfloor\frac{\theta^2}{4}\right\rfloor.
\end{align*}
For sufficiently large $\theta$, the strong chromatic index satisfies
\begin{align*}
   \chi'_s(G)\le W_A(G)+6\cdot\theta^{7/4}\sqrt{\log\theta}.
\end{align*}
\end{theorem}

By interchanging $A$ and $B$, we may replace $W_A(G)$ in both bounds by $\min\{W_A(G),W_B(G)\}$. Theorem~\ref{thm:general} proves Conjecture~\ref{conj:ore} fractionally and asymptotically. The proof adapts the column method of Luo, Yu, and Zhou~\cite{LYZ}.

\begin{figure}[H]
\centering
\begin{tikzpicture}[x=7mm,y=7mm,line width=0.55pt]
  \foreach \arm/\offset in {2/0,3/5} {
    \begin{scope}[shift={(\offset,0)}]
    \draw (120:1) -- (0,0) -- (240:1) (0,0) -- (\arm,0);
    \fill (120:1) circle[radius=1.35pt] (240:1) circle[radius=1.35pt];
    \foreach \i in {0,...,\arm}
    \fill (\i,0) circle[radius=1.35pt];
    \node at ({0.5*\arm-0.25},-1.35) {$S_{1,1,\arm}$};
    \end{scope}
  }
\end{tikzpicture}
\caption{$S_{1,1,2}$ (fork) and $S_{1,1,3}$.}
\label{fig:forbidden-trees}
\end{figure}
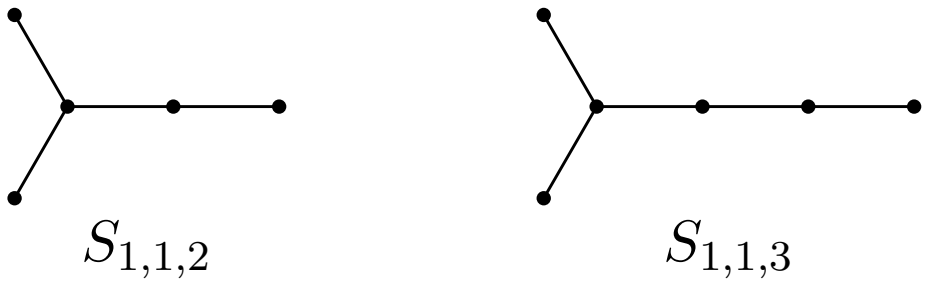

We next consider bipartite graphs with a forbidden induced tree. For positive integers $a,b,c$, let $S_{a,b,c}$ be the tree obtained by joining a new vertex to one endpoint of each of three vertex-disjoint paths on $a$, $b$, and $c$ vertices, respectively. In particular, the tree $S_{1,1,2}$ is called a \emph{fork}. The trees $S_{1,1,2}$ and $S_{1,1,3}$ are shown in Figure~\ref{fig:forbidden-trees}.

For a fixed graph $H$, a graph $G$ is said to be \emph{$H$-free} if it has no \emph{induced subgraph} isomorphic to $H$. In this paper, we also prove Conjecture~\ref{conj:ore} for $S_{1,1,3}$-free bipartite graphs.

\begin{theorem}\label{thm:s113}
Let $G$ be an $S_{1,1,3}$-free bipartite graph of Ore-degree $\theta$. Then
\begin{align}
   \chi'_s(G)\le\left\lfloor\frac{\theta^2}{4}\right\rfloor,
   \label{eq:s113}
\end{align}
which is sharp for any $\theta$.
\end{theorem}

We prove Theorem~\ref{thm:general} in Section~\ref{sec:general} and Theorem~\ref{thm:s113} in Section~\ref{sec:s113}.

\section{Fractional and asymptotic bounds}\label{sec:general}

Let $G$ be as in Theorem~\ref{thm:general}, and let $W=W_A(G)$. We may assume that $G$ has no isolated vertices, since deleting an isolated vertex preserves both chromatic indices, the Ore-degree, and $W$. Since $d(b)\le\theta-d(x)$ for every edge $xb$ with $x\in A$, we have
\begin{align}
   \sum_{b\in N(x)}d(b)
   \le d(x)(\theta-d(x))
   \le \left\lfloor\frac{\theta^2}{4}\right\rfloor
   \label{eq:oreload}
\end{align}
for each $x\in A$. Taking the maximum over $x\in A$ gives $W\le\lfloor\frac{\theta^2}{4}\rfloor$.

For a linear order $\sigma$ of $A$ and a vertex $b\in B$, let $c_\sigma(b)$ be the first neighbor of $b$ in $\sigma$. For $U\subseteq B$, the edges $c_\sigma(b)b$ with $b\in U$ form the \emph{column} for $\sigma$ and $U$. We use the following weighted version of the column lemma of Luo, Yu, and Zhou~\cite{LYZ}.

\begin{lemma}\label{lem:column}
Let $\sigma$ be a linear order of $A$, let $U\subseteq B$, and let $w_b$ be a positive integer for each $b\in U$. Then a palette of size
\begin{align*}
   P=\max_{x\in A}\sum_{b\in N(x)\cap U}w_b
\end{align*}
suffices to assign $w_b$ distinct colors to each edge $c_\sigma(b)b$ with $b\in U$ so that edges that conflict in $G$ receive disjoint sets of colors.
\end{lemma}

\begin{proof}
Process the edges of the column in the order of their endpoints in $A$ under $\sigma$, breaking ties arbitrarily. Let $xb$ be the edge being processed, and let $x'b'$ be an earlier edge that conflicts with $xb$. No two edges of the column are incident with the same vertex of $B$, so $b'\ne b$. If $x'=x$, then $b'\in N(x)$. Otherwise, $x'$ precedes $x=c_\sigma(b)$, so $x'b\notin E(G)$. Since $x'b'$ and $xb$ conflict, we must have $xb'\in E(G)$, and hence $b'\in N(x)$.

Thus the earlier edges that conflict with $xb$ have distinct endpoints in $(N(x)\cap U)\setminus\{b\}$. Together they forbid at most $P-w_b$ colors, so at least $w_b$ colors remain for $xb$.
\end{proof}

\subsection{The fractional bound}

For each linear order $\sigma$ of $A$, apply Lemma~\ref{lem:column} with $U=B$ and $w_b=d(b)$ to fix an assignment from a common palette of $W$ colors. Choose $\sigma$ uniformly at random and choose a color uniformly from the palette, independently of $\sigma$. Let $M$ be the induced matching of edges that receive the chosen color. For an edge $yb$ with $y\in A$ and $b\in B$, the probability that $y=c_\sigma(b)$ is $\frac{1}{d(b)}$. Conditional on this event, the probability that $yb$ receives the chosen color is $\frac{d(b)}{W}$. Consequently,
\begin{align*}
   \Pr(yb\in M)=\frac{1}{d(b)}\frac{d(b)}{W}=\frac{1}{W}.
\end{align*}
Assign weight $W\cdot\Pr(M=M_0)$ to each nonempty induced matching $M_0$. These weights have total at most $W$, and the weights of the matchings containing any given edge sum to $1$. Hence $\chi'_{s,f}(G)\le W$.

\subsection{The asymptotic bound}

We follow the two-stage argument of Luo, Yu, and Zhou~\cite{LYZ}. We first apply the Lov\'asz Local Lemma to choose orders of $A$ so that every edge has sufficiently many eligible columns. We then assign edges to eligible columns at random and apply the Lov\'asz Local Lemma again to control the column loads. We retain the degree $d(b)$ of the endpoint $b\in B$ in the eligibility estimate \eqref{eq:eligible}. This gives a bound on the expected load of column $j$ at $x\in A$ in terms of $\sum_{b\in N(x)}d(b)$ in \eqref{eq:load}.

We use two standard inequalities~\cite{JLR}: the Chernoff lower tail bound and Bernstein's inequality for the upper tail. If $X$ is a sum of independent Bernoulli random variables and $\mu=\mathbb{E}X>0$, then for $0<\delta<1$ and $t>0$,
\begin{align}
   \Pr(X\le (1-\delta)\mu)&\le \exp\left(-\frac{\delta^2\mu}{2}\right), \label{eq:lower}\\
   \Pr(X\ge\mu+t)&\le\exp\left(-\frac{t^2}{2(\mu+\frac{t}{3})}\right). \label{eq:upper}
\end{align}
We also use the symmetric Lov\'asz Local Lemma~\cite{AS}. Suppose that each event in a family has probability at most $p$ and is independent of the subfamily consisting of all but at most $D$ of the other events. If $\mathrm{e}p(D+1)\le 1$, then with positive probability none of the events occurs.

Assume that $\theta$ is sufficiently large, and let
\begin{align*}
   m=\lceil\theta^{3/2}\rceil\ \text{and}\ 
   \delta=\frac{\sqrt{12\log\theta}}{\theta^{1/4}}<\frac{1}{2},
\end{align*}
where $\log$ denotes the natural logarithm. Choose mutually independent uniform labels in $[0,1]$, one for each pair $(x,j)$ with $x\in A$ and $j\in\{1,2,\ldots,m\}$. For each $j$, let $\sigma_j$ be the order of $A$ by increasing label for that index. Ties have probability zero. For an edge $yb$ with $y\in A$ and $b\in B$, let
\begin{align*}
   C(y,b)=\{j:1\le j\le m,\ c_{\sigma_j}(b)=y\}
\end{align*}
denote the eligible indices for $yb$. In each order, $y$ is first among the neighbors of $b$ with probability $\frac{1}{d(b)}$, independently across the orders. Thus $|C(y,b)|$ has a binomial distribution with mean $\frac{m}{d(b)}$. The Chernoff lower tail bound~\eqref{eq:lower} and $d(b)\le\theta$ give
\begin{align*}
   \Pr\left(|C(y,b)|<(1-\delta)\frac{m}{d(b)}\right)
   \le \exp\left(-\frac{\delta^2m}{2d(b)}\right)
   \le \theta^{-6}.
\end{align*}
For $b\in B$, let $D_b$ be the event that an edge $yb$ with $y\in N(b)$ has fewer than $(1-\delta)\frac{m}{d(b)}$ eligible indices. Since $d(b)\le\theta$, the union bound gives $\Pr(D_b)\le\theta^{-5}$. The event $D_b$ uses only the labels at vertices in $N(b)$. It can therefore share labels with at most $\sum_{y\in N(b)}(d(y)-1)\le\theta^2$ other events. Since $\mathrm{e}\theta^{-5}(1+\theta^2)<1$, the Lov\'asz Local Lemma gives a choice of orders for which
\begin{align}
   |C(y,b)|\ge (1-\delta)\frac{m}{d(b)}
   \label{eq:eligible}
\end{align}
for every edge $yb$.

Fix such orders. Independently for each edge $yb$, choose $J(y,b)$ uniformly from $C(y,b)$ and assign $yb$ to column $J(y,b)$. For each $j$, let $U_j$ consist of the vertices $b\in B$ for which an incident edge is assigned to $j$. The only edge incident with $b$ that can be assigned to $j$ is $c_{\sigma_j}(b)b$, so the edges assigned to $j$ form the column for $\sigma_j$ and $U_j$.

For $x\in A$ and $1\le j\le m$, let $X_{x,j}=|N(x)\cap U_j|$. A vertex $b\in N(x)$ contributes to $X_{x,j}$ precisely when $J(c_{\sigma_j}(b),b)=j$. Since these events involve independent choices for distinct vertices $b$, the variable $X_{x,j}$ is a sum of independent indicators. By \eqref{eq:eligible},
\begin{align}
   \mathbb{E}X_{x,j}
      &=\sum_{b\in N(x)}\frac{1}{|C(c_{\sigma_j}(b),b)|}
       \le\frac{\sum_{b\in N(x)}d(b)}{(1-\delta)m}
       \le\frac{W}{(1-\delta)m}=:\lambda.
   \label{eq:load}
\end{align}

Let $L=5\log\theta$ and let $t=\sqrt{2\lambda L}+L$. By \eqref{eq:load}, $\lambda+t$ is at least $t$ above the mean of $X_{x,j}$. Applying Bernstein's inequality~\eqref{eq:upper} and using $\mathbb{E}X_{x,j}\le\lambda$, we obtain
\begin{align*}
   \Pr(X_{x,j}>\lambda+t)
   &\le \exp\left(-\frac{t^2}{2(\mathbb{E}X_{x,j}+\frac{t}{3})}\right)\\
   &\le \exp\left(-\frac{t^2}{2(\lambda+\frac{t}{3})}\right)
   \le \theta^{-5},
\end{align*}
where the last inequality follows from $t^2\ge 2L(\lambda+\frac{t}{3})$.
Let $F_{x,j}$ be the event that $X_{x,j}>\lambda+t$. The event $F_{x,j}$ depends only on the random choices $J(c_{\sigma_j}(b),b)$ for $b\in N(x)$. Thus $F_{x,j}$ and $F_{x',j'}$ can depend on a common choice only if $N(x)\cap N(x')\ne\emptyset$. For each $x$, there are at most $1+\sum_{b\in N(x)}(d(b)-1)\le 1+\theta^2$ such vertices $x'$, including $x$. Counting all $m$ indices $j'$, there are at most $m(1+\theta^2)-1$ other events that can involve any of the same choices as $F_{x,j}$. Since $\mathrm{e}\theta^{-5}m(1+\theta^2)<1$ for sufficiently large $\theta$, the Lov\'asz Local Lemma gives an assignment with $X_{x,j}\le\lambda+t$ for all $x$ and $j$.

By Lemma~\ref{lem:column} with $w_b=1$ for every $b\in U_j$, column $j$ can be colored with $\max_{x\in A}X_{x,j}$ colors. Using disjoint palettes for the columns, we obtain
\begin{align*}
   \chi'_s(G)
   &\le\sum_{j=1}^m\max_{x\in A}X_{x,j}
   \le m(\lambda+t)\\
   &=\frac{W}{1-\delta}+\sqrt{\frac{2mWL}{1-\delta}}+mL.
\end{align*}
Since $\delta<\frac{1}{2}$, the first term is at most $W+2W\delta$. Using $W\le\frac{\theta^2}{4}$ and $m\le 2\theta^{3/2}$, we obtain
\begin{align*}
   2W\delta &\le \sqrt{3}\,\theta^{7/4}\sqrt{\log\theta},\\
   \sqrt{\frac{2mWL}{1-\delta}} &\le \sqrt{10}\,\theta^{7/4}\sqrt{\log\theta},\\
   mL &\le 10\theta^{3/2}\log\theta\le \theta^{7/4}\sqrt{\log\theta}
\end{align*}
for all sufficiently large $\theta$. Since $\sqrt{3}+\sqrt{10}+1<6$, this proves the bound in Theorem~\ref{thm:general}.

\section{\texorpdfstring{$S_{1,1,3}$}{S(1,1,3)}-free bipartite graphs}\label{sec:s113}

The proof of Theorem~\ref{thm:s113} uses the following bounds for small Ore-degree and for fork-free bipartite graphs.

\begin{lemma}\label{lem:small-ore}
If $G$ is a bipartite graph with $\theta(G)\le 4$, then $\chi'_s(G)\le\lfloor\frac{\theta(G)^2}{4}\rfloor$.
\end{lemma}

\begin{proof}
The bound is immediate for $\theta(G)\le 2$, since the edges of $G$ form a matching. If $\theta(G)=3$, then $\Delta(G)\le 2$ and no two vertices of degree $2$ are adjacent. Every component therefore has at most two edges, and two colors suffice.

Assume that $\theta(G)=4$. Then $\Delta(G)\le 3$, and every vertex of degree $3$ has only neighbors of degree $1$. Thus any component containing a vertex of degree $3$ is a star and admits a strong edge coloring with three colors. All other components are paths or even cycles. On a path, repeat the color sequence $1,2,3$. On an even cycle, choose a starting edge and color the edges in order around the cycle. If the length is divisible by $4$, repeat $1,2,3,4$. Otherwise, the length is $6+4k$ for some nonnegative integer $k$. Color the first six edges with $1,2,3,1,2,3$ and then use $k$ repetitions of $1,2,3,4$. Then every three consecutive edges of the cycle have distinct colors.
\end{proof}

\begin{lemma}\label{lem:fork}
Every fork-free bipartite graph $G$ satisfies $\chi'_s(G)\le\lfloor\frac{\theta(G)^2}{4}\rfloor$.
\end{lemma}

To prove Lemma~\ref{lem:fork}, we need to use the following characterization of fork-free graphs given by Alekseev~\cite{Alekseev}.

\begin{lemma}[Alekseev~\cite{Alekseev}]\label{lem:alekseev}
    Every connected fork-free bipartite graph is a path, an even cycle, or a graph obtained from a complete bipartite graph by deleting a (possibly empty) matching.
\end{lemma}

\begin{proof}[Proof of Lemma~\ref{lem:fork}]
Since distinct components can use the same colors, it suffices to consider a connected graph. Let $\theta=\theta(G)$. By Lemma~\ref{lem:small-ore}, we may assume $\theta\ge 5$. Then $\Delta(G)\ge 3$, so Lemma~\ref{lem:alekseev} implies that $G$ is obtained from a complete bipartite graph by deleting a matching. Let $G=K_{a,b}-M$, where $1\le a\le b$ and $M$ is a matching of $K_{a,b}$. Let $A$ and $B$ be the parts of sizes $a$ and $b$, respectively, and let $r=|M|\le a$.

If $r<a$, choose a vertex not covered by $M$ in each part. These two vertices are adjacent in $G$ and have degree sum $a+b$, so $a+b\le\theta$. It follows that
\begin{align*}
   \chi'_s(G)\le |E(G)|=ab-r\le ab
   \le\left\lfloor\frac{(a+b)^2}{4}\right\rfloor
   \le\left\lfloor\frac{\theta^2}{4}\right\rfloor.
\end{align*}

If $r=a<b$, each vertex of $A$ has degree $b-1$, and a vertex of $B$ not covered by $M$ is adjacent to every vertex of $A$ and has degree $a$. Hence $a+b-1\le\theta$, and
\begin{align*}
   \chi'_s(G)\le |E(G)|=a(b-1)
   \le\left\lfloor\frac{(a+b-1)^2}{4}\right\rfloor
   \le\left\lfloor\frac{\theta^2}{4}\right\rfloor.
\end{align*}

Finally, assume that $r=a=b$. Every vertex has degree $a-1$, so $2(a-1)\le\theta$. Label the vertices of $A$ by $x_1,x_2,\ldots,x_a$ and those of $B$ by $y_1,y_2,\ldots,y_a$ so that $M=\{x_i y_i:1\le i\le a\}$. For each $1\le i<j\le a$, the edges $x_i y_j$ and $x_j y_i$ form an induced matching because $x_i y_i$ and $x_j y_j$ have been deleted. These matchings partition $E(G)$, and $a\ge 2$ since $G$ has an edge. Hence
\begin{align*}
   \chi'_s(G)\le\binom{a}{2}\le(a-1)^2
   \le\left\lfloor\frac{\theta^2}{4}\right\rfloor.
\end{align*}
\end{proof}

In an $S_{1,1,3}$-free bipartite graph, vertices of different degrees with a common neighbor have nested neighborhoods. We use this property to show that in each connected component with an edge, some edge joins vertices attaining the maximum degrees of the two parts within that component. For an edge incident with a vertex whose degree is below the maximum in its part, we also bound the number of edges that conflict with it.

\begin{lemma}\label{lem:nested}
Let $u$ and $v$ be distinct vertices in the same part of an $S_{1,1,3}$-free bipartite graph $G$, and assume that they have a common neighbor. If $|N(u)\setminus N(v)|\ge 2$, then $N(v)\subseteq N(u)$. Consequently, if neither neighborhood contains the other, then each of $N(u)\setminus N(v)$ and $N(v)\setminus N(u)$ has size $1$. In particular, if $d(u)<d(v)$, then $N(u)\subsetneq N(v)$.
\end{lemma}

\begin{proof}
Let $w$ be a common neighbor of $u$ and $v$. If $N(u)\setminus N(v)$ contains distinct vertices $a$ and $b$ and $N(v)\setminus N(u)$ contains a vertex $c$, then the six vertices $u,v,w,a,b,c$ induce a copy of $S_{1,1,3}$ with edge set $\{ua,ub,uw,wv,vc\}$. The only possible additional edges among these vertices are $va$, $vb$, and $uc$, none of which is present by the choice of $a$, $b$, and $c$. This contradicts the assumption that $G$ is $S_{1,1,3}$-free and proves the first assertion.

If neither neighborhood contains the other, applying the first assertion to $(u,v)$ and to $(v,u)$ gives $|N(u)\setminus N(v)|=|N(v)\setminus N(u)|=1$. In that case $d(u)=d(v)$. Thus if $d(u)<d(v)$, the neighborhoods are comparable by inclusion and $N(u)\subsetneq N(v)$.
\end{proof}

\begin{lemma}\label{lem:maxedge}
Let $G$ be a connected $S_{1,1,3}$-free bipartite graph with parts $A$ and $B$ and at least one edge. If $p$ and $q$ are the maximum degrees in $A$ and $B$, respectively, then $\theta(G)=p+q$.
\end{lemma}

\begin{proof}
Choose vertices $u\in A$ and $v\in B$ with $d(u)=p$ and $d(v)=q$ at minimum distance from each other. Suppose that $u$ and $v$ are not adjacent, and let $v_0,v_1,\ldots,v_\ell$ be a shortest path from $v_0=u$ to $v_\ell=v$. Since $u$ and $v$ lie in opposite parts, $\ell\ge 3$. The vertex $v_2$ lies in $A$ and has degree less than $p$: if $d(v_2)=p$, then $v_2$ and $v$ would be a pair with the required degrees at a smaller distance. Since $v_2$ and $u$ share the neighbor $v_1$, Lemma~\ref{lem:nested} gives $N(v_2)\subsetneq N(u)$. But then $uv_3\in E(G)$, contradicting the choice of a shortest path. Thus $uv$ has degree sum $p+q$. No edge has a larger degree sum, so $\theta(G)=p+q$.
\end{proof}

\begin{lemma}\label{lem:extension}
Let $G$ be an $S_{1,1,3}$-free bipartite graph with parts $A$ and $B$, and let $p$ and $q$ be the maximum degrees in $A$ and $B$, respectively. If $x\in A$ has $d(x)<p$, then every edge incident with $x$ conflicts with at most $pq-1$ other edges of $G$.
\end{lemma}

\begin{proof}
Let $y\in N(x)$. For each $a\in N(y)$, we have $|N(a)\cup N(x)|\le p$. Indeed, if one neighborhood contains the other, the union has size at most $p$. Otherwise, $a$ and $x$ have the common neighbor $y$, so Lemma~\ref{lem:nested} gives $|N(a)\setminus N(x)|=1$. In that case the union has size $d(x)+1\le p$. In either case, $|N(a)\setminus N(x)|\le p-d(x)$.

An edge is equal to $xy$ or conflicts with it if and only if its endpoint in $B$ lies in $N(x)$ or its endpoint in $A$ lies in $N(y)$. First count the edges with an endpoint in $N(x)$. For each $a\in N(y)$, the remaining edges incident with $a$ join it to vertices in $N(a)\setminus N(x)$. The total number counted is
\begin{align*}
   \sum_{b\in N(x)}d(b)+\sum_{a\in N(y)}|N(a)\setminus N(x)|\le qd(x)+d(y)\bigl(p-d(x)\bigr)\le pq.
\end{align*}
This count includes $xy$, leaving at most $pq-1$ other edges that conflict with it.
\end{proof}

\begin{proof}[Proof of Theorem~\ref{thm:s113}]
We proceed by induction on $|V(G)|$. The edgeless case is immediate. Let $k=\lfloor\frac{\theta^2}{4}\rfloor$. If $G$ is disconnected, each component has Ore-degree at most $\theta$, so by induction it can be colored from the same palette of $k$ colors. Assume that $G$ is connected and has an edge. If $G$ is fork-free, the result follows from Lemma~\ref{lem:fork}.

Otherwise, let $u,a,b,w,x$ be vertices that induce a fork with edges $ua,ub,uw,wx$. The vertices $u$ and $x$ share the neighbor $w$, and $a$ and $b$ lie in $N(u)\setminus N(x)$. By Lemma~\ref{lem:nested}, $N(x)\subseteq N(u)$, so $d(x)\le d(u)-2$. Let $A$ be the part containing $x$ and let $B$ be the other part. If $p$ and $q$ are the maximum degrees in $A$ and $B$, respectively, then $d(x)\le p-2<p$. Moreover, Lemma~\ref{lem:maxedge} gives $p+q=\theta$, and hence
\begin{align*}
   pq\le\left\lfloor\frac{(p+q)^2}{4}\right\rfloor\le k.
\end{align*}

Let $H=G-x$. The graph $H$ is $S_{1,1,3}$-free and has Ore-degree at most $\theta$. By induction, $H$ admits a strong edge coloring from the palette of $k$ colors. Since $H$ is induced, two edges of $H$ conflict in $G$ exactly when they conflict in $H$. The coloring of $H$ is therefore a partial strong edge coloring of $G$.

Color the edges incident with $x$ one at a time. By Lemma~\ref{lem:extension}, each such edge conflicts with at most $pq-1\le k-1$ other edges in all of $G$. At each step, the previously colored edges that conflict with the edge being colored forbid at most $k-1$ colors. Thus an available color extends the partial coloring. This proves \eqref{eq:s113}.

A connected induced subgraph of a complete bipartite graph is complete bipartite whenever it has an edge. Thus the complete bipartite graphs in \eqref{eq:sharp} are $S_{1,1,3}$-free and attain the bound.
\end{proof}

\section*{Declaration of generative AI use}
The authors formulated Conjecture~\ref{conj:ore} and directed the investigation toward sharp bounds for bipartite graphs with forbidden induced subgraphs. On October 14, 2026, they used OpenAI's ChatGPT (GPT-6 Astra, accessed at \url{https://chatgpt.com/}) to help develop the proofs for fork-free and $S_{1,1,3}$-free bipartite graphs and prepare the initial draft. In particular, GPT-6 Astra drew their attention to Alekseev's characterization, which they used in the fork-free proof. In a later revision, the authors specified a sharper count of conflicting edges in the induction, which removed an extra term from the $S_{1,1,3}$-free bound.

On November 30, the authors proposed adapting Luo, Yu, and Zhou's column method to the Ore-degree setting. They used GPT-6.2 Sol to help choose the weights for the fractional coloring and bound the expected column loads using the degrees of individual neighbors. The resulting arguments established Conjecture~\ref{conj:ore} fractionally and asymptotically. On December 2, the authors used GPT-6.2 Sol to refine the estimates involving neighborhood degree sums and revise the exposition of both proofs. The author independently verified the proofs and calculations, carefully edited the text, and takes full responsibility for the final manuscript.

\end{document}